\documentclass[11pt,letterpaper]{article}
\usepackage[hmargin=1in,vmargin=.94in]{geometry}
\usepackage{amsmath,amssymb,amsthm}
\usepackage{microtype}
\usepackage{tikz}
\usepackage[hidelinks]{hyperref}
\hypersetup{
  pdftitle={A Constant-Density Gap for Snakes and Coils in the Hypercube},
  pdfauthor={Kevin M. Byrnes, Eric T. Harley, Florin Spinu},
  pdfkeywords={snake-in-the-box, coil-in-the-box, hypercube, induced paths, induced cycles}
}
\newtheorem{theorem}{Theorem}
\newtheorem{lemma}{Lemma}
\newcommand{\F}{\mathbb F}
\tikzset{
  inS/.style={circle,draw,fill=black,inner sep=0pt,minimum size=5pt},
  inY/.style={circle,draw,fill=white,line width=.7pt,inner sep=0pt,minimum size=5pt},
  inT/.style={inY,double, double distance=1.1pt},
  object/.style={line width=1pt},
  outside/.style={densely dashed,line width=.7pt},
  cut/.style={line width=.45pt},
  lab/.style={font=\small,inner sep=2pt}
}
\title{A Constant-Density Gap for Snakes and Coils\\in the Hypercube}
\author{Kevin M. Byrnes \qquad Eric T. Harley \qquad Florin Spinu}
\date{}

\begin{document}
\maketitle

\begin{abstract}
The snake-in-the-box and coil-in-the-box problems ask for the maximum
numbers $P_n$ and $S_n$ of vertices in an induced path and an induced
cycle, respectively, in the $n$-dimensional hypercube. 
We prove that $\limsup_{n\to\infty}\max\{S_n,P_n\}/2^{n-1}\le 5472/5473<1$.
Thus both densities stay a fixed distance below one half for all
sufficiently large $n$. We count short subpaths by translating them
to start in a common set of vertices in the complement. A covering
lemma for pairs of opposite corners of squares allows us to bound
the number of possible translations after setting aside a controlled
number of positions.
\end{abstract}


\section{Introduction}\label{sec:intro}

The vertices of the hypercube $Q_n$ are the vectors in $\F_2^n$, with two vertices adjacent if they differ in exactly one coordinate. 
A \emph{snake} is an induced path in $Q_n$, and a \emph{coil} is an induced cycle. 
In either case we require that no chords are present, i.e. no two nonconsecutive vertices are adjacent.
Let $P_n$ and $S_n$ be the maximum numbers of vertices in a snake and
a coil, respectively.

For $n\ge 2$, each vertex of a snake or coil on $z$ vertices has at least $n-2$
neighbors in its complement, while each vertex in the complement
has at most $n$ neighbors on the snake or coil. Counting the edges
joining these two sets gives $(n-2)z\le n(2^n-z)$, and hence
$z/2^{n-1}\le n/(n-1)=1+O(n^{-1})$.
Improvements to this elementary upper bound for coils (called snakes
in much of the earlier literature) can be found in
\cite{EL,LukitovanZanten2001,Snevily1994,Solovjeva1987,Zemor1997}.
Byrnes, Harley, and Spinu \cite{BHS2026} obtained the
asymptotic upper bound
\[
\frac{S_n}{2^{n-1}} \le
1-\frac{1}{30\sqrt{3n}}+O(n^{-1}).
\]
All of these upper bounds tend to one.
In his survey, M\"utze \cite[Problem P15]{Mutze} identified
the existence of a constant $\lambda<1$ such that
$S_n\le\lambda 2^{n-1}$ for all sufficiently large $n$
as the most interesting open problem for coils.
We resolve this problem by showing that the densities of both
snakes and coils are asymptotically bounded away from one half.

\begin{theorem}\label{thm:gap}
For $n\ge 2$, let $N=2^{n-1}$ and $C=2736$. Then
\begin{equation}\label{eq:finite}
  \frac{\max\{S_n,P_n\}}{N}
  \le \frac{1+10/(2CN)}{1-1/n+1/(2C)}.
\end{equation}
In particular,
\begin{equation}\label{eq:limit}
  \limsup_{n\to\infty}\frac{\max\{S_n,P_n\}}{2^{n-1}}
  \le \frac{5472}{5473}<1.
\end{equation}
\end{theorem}

The finite bound \eqref{eq:finite} is less than one for $n\ge 5473$.

Suppose a snake or coil on $z$ vertices occupies nearly half the cube
for large $n$. Then only a small fraction of the cube's edges have
both endpoints in its complement.
Write $e_i$ for the $i$th standard basis vector of $\F_2^n$.
By averaging over the coordinate directions, we can choose an
index $i_*$ so that the set $T$ of complement vertices whose
translates by $e_{i_*}$ remain in the complement satisfies
$|T|\le 2^n-2z+2z/n$ (Section~\ref{sec:starts}).
Thus $T$ is small relative to the cube. Yet every window of eight
consecutive interior vertices of a sufficiently long snake or coil
contains a subpath of at most three edges whose translate by a unit
vector starts in $T$ and returns to the snake or coil
(Lemma~\ref{lem:return}).
Our strategy is to bound the number of windows by a constant
multiple of $|T|$, independently of $n$.

The difficulty is that many windows may share a translated starting
vertex. Once the translating direction is specified, however, the
original starting vertex is determined and belongs to at most eight
windows. We therefore seek to bound the number of possible
translating directions at each vertex of $T$.

Label each edge by the basis vector corresponding to the coordinate
it changes. The unordered pair of labels at an interior vertex
is its \emph{transition type}: given the incoming label, the type
determines the outgoing label.
Since translation preserves edge labels, knowing the transition
types of the original vertices allows us to follow a translated
subpath without knowing the translating direction, with at most
two choices for the first step.
We show that, after setting aside at most a constant multiple of
$|T|$ interior vertices, all but a bounded number of the retained
neighbors of each complement vertex have the same transition type.
This limits the possible translated walks and hence the possible
translating directions.
The main tool is a covering lemma for pairs of vertices of different
types, proved by minimizing a sum of squares.

\section{A common set of starting vertices}\label{sec:starts}

Throughout, $n\ge 2$. Fix a snake or coil with vertex set $S$, and put
\[
 z=|S|,\qquad Y=\F_2^n\setminus S,\qquad N=2^{n-1},\qquad
 G=2(N-z)+\frac{2z}{n}.
\]
Our goal is $z\le CG+10$ with $C=2736$. Write $\deg_U(v)$ for
the number of neighbors of $v$ in a set $U$. We identify the
\emph{label} or \emph{direction} of an edge with the sum of its endpoints.
Thus labels such as $a,b,\nu,\alpha,\gamma$ and $w_i$ denote unit vectors.
Translation preserves adjacency and labels.

For $1\le i\le n$, let $T_i=\{w\in Y:w+e_i\in Y\}$.
To estimate the size of a smallest $T_i$, count the edges between $S$
and $Y$. There are $z$ edges within a coil and $z-1$ within a snake,
including the case of a single vertex. Subtracting twice this number
from $nz$ gives $(n-2)z+\delta$ edges between $S$ and $Y$, where
$\delta=0$ for a coil and $\delta=2$ for a snake. Hence
\begin{equation}\label{eq:degree}
 \sum_{i=1}^n |T_i|=\sum_{w\in Y}\deg_Y(w)
 =n(2N-z)-(n-2)z-\delta=nG-\delta\ge 0.
\end{equation}
Choose $i_*$ so that $|T_{i_*}|=\min_{1\le i\le n}|T_i|$, and put
\[
  T=T_{i_*},\qquad t=|T|,\qquad Z=Y\setminus T.
\]
Averaging in \eqref{eq:degree} gives $t\le G$.
Since $Z+e_{i_*}\subseteq S$, every vertex of $Z$ has at most two neighbors
in $Z$. Consequently every \emph{three-leaf star} in $Y$, consisting of
a center and three distinct neighbors of the center in $Y$, meets $T$.
This translation observation is closely related to the argument used
by Z\'emor~\cite[proof of Lemma~3.1]{Zemor1997} for coils.

By \eqref{eq:degree}, $G\ge 0$ for every snake or coil. Coils have even order
since parity of the coordinate sum gives a bipartition of $Q_n$.
Thus a coil with fewer than twelve vertices has at most ten, and
$z\le CG+10$ holds for these coils and for snakes with at most nine
vertices. We may now assume $z\ge 12$ for coils and $z\ge 10$ for snakes.

Let $I$ be the set of positions of degree two in $S$. We identify
positions with the corresponding vertices. Fix an order along the
snake or around the coil. A \emph{window} consists of eight consecutive
positions in $I$ in this order. The number of windows is
\begin{equation}\label{eq:windows}
 M=\begin{cases}
 z-9 &\text{for a snake},\\
 z   &\text{for a coil}.
 \end{cases}
\end{equation}
A snake has $(z-2)-8+1$ windows, and a coil has one per vertex.
Adjoining the preceding and following vertices to a window gives an
induced path on ten vertices. On a snake these may be endpoints; on
a coil they are distinct and the other arc has $z-9\ge 3$ edges.

\begin{lemma}\label{lem:return}
Under the standing assumptions of Section~\ref{sec:starts}, every
window contains a consecutive subpath $V_0,\ldots,V_k$, traversed in
either direction, for which there is a direction $\nu$ such that, with
$x_i=V_i+\nu$,
\begin{equation}\label{eq:return}
 1\le k\le 3,\qquad x_0\in T,\qquad
 x_i\in Y\quad(0\le i<k),\qquad x_k\in S.
\end{equation}
\end{lemma}
\begin{proof}
See Appendix~\ref{app:return}.
\end{proof}

\begin{figure}[htb]
\centering
\begin{tikzpicture}[x=2.15cm,y=1.15cm,font=\small]
  \foreach \i in {0,1,2,3}{
    \coordinate (v\i) at (\i,1);
    \coordinate (x\i) at (\i,0);
  }
  \foreach \i/\j/\ellname in {0/1/a,1/2/b,2/3/c}
    \draw[object] (v\i) -- node[lab,above] {$\ellname$} (v\j);
  \foreach \i/\j/\ellname in {0/1/a,1/2/b}
    \draw[outside] (x\i) -- node[lab,below] {$\ellname$} (x\j);
  \draw[cut] (x2) -- node[lab,below] {$c$} (x3);
  \foreach \i in {0,1,2}
    \draw[cut] (v\i) -- node[lab,right] {$\nu$} (x\i);
  \draw[object] (v3) -- node[lab,right] {$\nu$} (x3);
  \foreach \i in {0,1,2,3}
    \node[inS,label=above:$V_{\i}$] at (v\i) {};
  \node[inT,label=below:{$x_0=s$}] at (x0) {};
  \foreach \i in {1,2}
    \node[inY,label=below:$x_{\i}$] at (x\i) {};
  \node[inS,label=below:$x_3$] at (x3) {};
\end{tikzpicture}
\caption{A return arm of three edges and its translate by $\nu$.
The translate starts at $s\in T$ and first meets $S$ at $x_3$.
In both figures solid dots denote vertices of $S$, open circles denote
vertices of $Y$, and a double circle marks a vertex in $T$.}
\label{fig:return}
\end{figure}
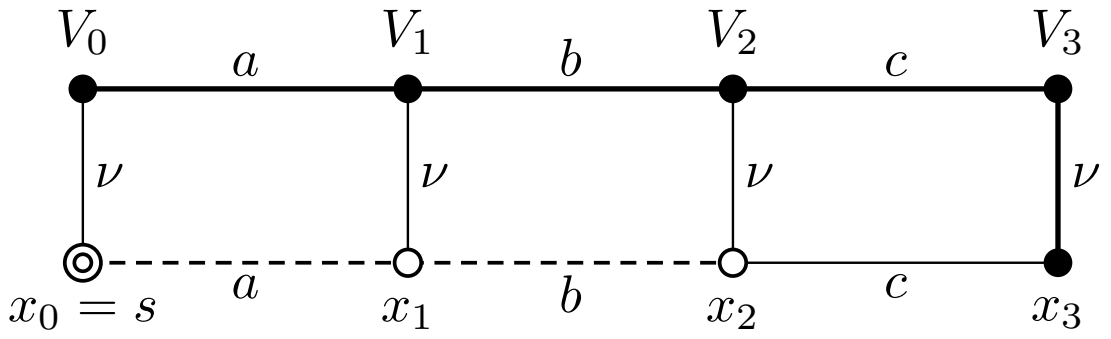

We call such a subpath a \emph{return arm} (Figure~\ref{fig:return}).
To find one, we translate by the label of an edge in the window.
This interchanges its endpoints, so a walk toward the edge from a
vertex whose translate is in $T$ must reach $S$ under translation.
Appendix~\ref{app:return} finds a three-leaf star among the possible
starting translates, each within three steps of a return.

\section{Counting intact windows}\label{sec:count}

To count windows by their translated starts, we need to control the
number of translating directions at each $s\in T$. We do so by
following a return arm one edge at a time.

For $A\in I$, the \emph{transition type} $\tau(A)$ is the unordered
pair of labels of the two edges of $S$ incident to $A$. Suppose we
retain a set $X\subseteq I$ and set aside $h=|I\setminus X|$ positions.
A window is \emph{intact} if all eight positions belong to $X$.
Setting positions aside has no effect on the edges, degrees or
transition types in the original snake or coil.

For each $x\in Y$ with at least one neighbor in $X$, select a most
frequent transition type among its neighbors in $X$, with ties broken
once and for all. Call a neighbor in $X$ \emph{exceptional at $x$}
if its type differs from the selected type.

\begin{lemma}\label{lem:count}
Under the standing assumptions of Section~\ref{sec:starts}, let
$P\ge 0$. If each $x\in Y$ has at most $P$ exceptional neighbors in $X$,
then
\begin{equation}\label{eq:count}
 M\le 8h+8t(5P+4).
\end{equation}
\end{lemma}

\begin{proof}
A position belongs to at most eight windows, so at most $8h$ windows
fail to be intact. Fix $s\in T$ and let $\Lambda_s$ be the set of all
directions $\nu$ in \eqref{eq:return} with $x_0=s$ arising from return
arms in intact windows. We bound $|\Lambda_s|$ by following a translated
arm from $s$ without knowing $\nu$.

At $x_i$ for $i<k$, the vertex $V_i$ is a neighbor in $X$.
There is a disagreement at step $i$ if $V_i$ is exceptional at $x_i$.
Until the first disagreement, the selected type tells us the two
labels at $V_i$. Since translation preserves labels, the first step
has at most two choices. At each subsequent step the incoming label
determines the outgoing label, since the arm cannot retrace an edge. A missing
selection or one that omits the incoming label allows no continuation
in agreement with the selections.

The first disagreement can occur only at depths $0,1,2$, so there are
at most $1+2+2=5$ possible vertices $x_i$ at which it can occur.
At each, at most $P$ exceptional neighbors $V_i$ are available, each
determining $\nu=x_i+V_i$. If there is no disagreement, each initial
choice determines the walk until its first hit $x_k$ in $S$, if any.
By \eqref{eq:return}, this is the only possible terminal vertex for
that choice. It has at most two neighbors $V_k$ in $S$, each determining
$\nu=x_k+V_k$. This count uses only $V_k\in S$, not $V_k\in X$.
Thus $|\Lambda_s|\le 5P+4$.

By Lemma~\ref{lem:return}, we can assign to each intact window a pair
$(s,\nu)$ obtained from one of its return arms. The pair determines
$V_0=s+\nu$, which belongs to at most eight windows. Summing over
$s\in T$ gives at most $8t(5P+4)$ intact windows.
\end{proof}

It remains to find a set $X$ for which $h$ is bounded by a constant
multiple of $t$ and $P$ is bounded independently of $n$. To this end,
we consider pairs of neighbors of different types at a vertex of $Y$.

\section{Covering pairs of different types}\label{sec:cover}

Two distinct neighbors $A=x+a$ and $B=x+b$ of a vertex $x$ are
opposite corners of a square. They have a second common neighbor
$y=x+a+b$. We will use this second meeting of $A$ and $B$ to
control the types at many vertices by covering pairs at relatively
few vertices.

\begin{lemma}\label{lem:cover}
Let $K\subseteq H\subseteq\F_2^n$, and call the vertices of $H$
\emph{sites}. Let $U\subseteq\F_2^n\setminus H$. Each $A\in U$ has a
type and a set $F(A)$ of at most $d$ forbidden directions, where $d$
is a nonnegative integer. Say that two distinct vertices of $U$
\emph{meet} at a site if both are adjacent to it. Suppose that whenever
$A=x+a$ and $B=x+b$ of different types meet at $x\in H$,
\begin{equation}\label{eq:square}
 b\notin F(A),\quad a\notin F(B)
 \quad\Longrightarrow\quad x+a+b\in K.
\end{equation}
There is a family of at most $4(d+1)|K|$ vertex-disjoint pairs of
vertices of $U$ of different types meeting at sites of $K$ that
covers every pair of vertices of $U$ of different types meeting at
a site of $K$: at least one endpoint of each such pair belongs to a
pair in the family. For two types, the bound is $2(d+1)|K|$.

After omitting the endpoints of any family with this covering property
from $U$, at each $x\in H$ at most $2d$ remaining neighbors in $U$
differ from any selected most frequent type (zero exceptions if no
neighbors remain).
\end{lemma}

\begin{proof}
Choose an inclusion-maximal family of pairs of different types meeting
in $K$, requiring only that no vertex of $U$ occur twice. Its endpoints
cover all the indicated pairs by maximality. We bound the size of
\emph{any} such disjoint family.

Suppose first that the two types are red and blue. Each pair could be
assigned to a site in $K$ where its vertices meet, but many pairs might
be assigned to the same site. Instead, allow each paired vertex $A$ to
distribute one unit of mass among all the sites in $K$ adjacent to it.
Write $p_{Ax}$ for the mass assigned to $x$ in row $A$, with zero entries
at nonadjacent sites. Require
\[
 p_{Ax}\ge 0,\qquad \sum_{x\in K}p_{Ax}=1,\qquad
 \sum_{A\ \mathrm{red}}p_{Ax}=\sum_{B\ \mathrm{blue}}p_{Bx}=L_x
 \quad(x\in K).
\]
Here $L_x$ is the common load at site $x$, which may vary with the array.
The initial assignment of both units of each pair to a common site
satisfies these conditions. Among all such arrays, choose one minimizing
$\sum_{A,x}p_{Ax}^2$. A minimum exists since the feasible set is closed
and contained in a finite product of unit intervals.

Fix $x\in K$. The quantity we wish to bound is $L_x$. By balance,
\[
 L_x^2=\sum_{A\ \mathrm{red}}\sum_{B\ \mathrm{blue}} p_{Ax}p_{Bx}.
\]
Every red row with positive mass at $x$ must therefore be compared
with every blue row with positive mass there. Restricting the sum to
the original pairs would miss the products between rows from different
pairs. We assign each positive product to one of its two rows and
bound the sum assigned to each row. Write $A=x+a$, $B=x+b$, $r=p_{Ax}$ and $s=p_{Bx}$.

If $b\in F(A)$, we may assign $rs$ to $A$, and if $a\in F(B)$, we
may assign it to $B$. When both hold, choose one of the two rows.
For fixed $x$ and $A$, different partners $B$ give distinct directions
$b$. At most $d$ products are therefore assigned to $A$ in this way,
and their sum is at most $dr$ since $s\le 1$. The same bound holds
for a blue row with $s$ in place of $r$.

Otherwise $y=A+b=B+a$ belongs to $K$ by \eqref{eq:square}, and
$y\ne x$. Transfer $\epsilon$ from $x$ to $y$ in both rows $A,B$.
For $0<\epsilon\le\min\{r,s\}$, all entries remain nonnegative, the
row sums are unchanged, and the two colors remain balanced at both
sites. By minimality the change in the sum of squares satisfies
\[
 2\epsilon(p_{Ay}+p_{By}-r-s)+4\epsilon^2\ge 0.
\]
Dividing by $2\epsilon$ and letting $\epsilon$ decrease to zero gives
$p_{Ay}+p_{By}\ge r+s$. Hence $p_{Ay}\ge s$ or $p_{By}\ge r$,
since otherwise the sum would be less than $r+s$.
In the first case we can assign $rs$ to $A$ at a cost of at most
$r p_{Ay}$, and in the second to $B$ at a cost of at most $s p_{By}$.
Again make just one assignment.

For fixed $x$ and $A$, distinct partners $B=x+b$ give distinct sites
$y=A+b$. The sum of the products assigned to $A$ by this last rule
is therefore at most $r\sum_{y\in K\setminus\{x\}}p_{Ay}\le r$.
The same argument applies to each blue row. Summing both bounds gives
\[
 L_x^2\le (d+1)\biggl(\sum_{A\ \mathrm{red}}p_{Ax}
                         +\sum_{B\ \mathrm{blue}}p_{Bx}\biggr)
          =2(d+1)L_x.
\]
Thus $L_x\le 2(d+1)$, and $\sum_{x\in K}L_x$ counts the red rows,
one for each pair. This proves the bound for two types.

For any number of types, color the types red or blue. Averaged over
all such colorings, half the pairs have opposite colors. Choose a
coloring retaining at least this many pairs and apply the preceding
argument to the rows of just these pairs. Every red-blue comparison
is still between different original types, so \eqref{eq:square} still
applies. This gives the bound $4(d+1)|K|$.

Finally, omit the endpoints of any family with the covering property.
If two remaining vertices of different types meet at $x\in H$, at least one of the
two exclusions in \eqref{eq:square} must fail. Otherwise they also
meet in $K$, contrary to the covering property. Suppose $x$ has $m>0$
remaining neighbors in $U$, with type class sizes $m_i$. For each
fixed first vertex at most $d$ choices of the second fail the first
exclusion, and for each fixed second vertex at most $d$ choices of
the first fail the second. Counting ordered pairs of different types
gives
\[
 m(m-\max_i m_i)\le m^2-\sum_i m_i^2\le 2dm.
\]
Dividing by $m$ proves the assertion.
\end{proof}

\section{Two applications of the covering lemma}\label{sec:proof}

We will apply Lemma~\ref{lem:cover} with $H=Y$ and with transition
types on interior positions of $S$. The second common neighbor in
\eqref{eq:square} need not belong to $T$. We first cover pairs with
one vertex in $S$ and the other in $Z=Y\setminus T$ to determine which
vertices of $Z$ to add to $T$.

\begin{proof}[Proof of Theorem~\ref{thm:gap}]
Apply Lemma~\ref{lem:cover} with $H=K=T$ and $U=S\cup Z$, using $S$
and $Z$ as the two types. Forbid at each vertex the directions to its
neighbors of the same type. Since both induced subgraphs have maximum
degree at most two, we can take $d=2$. If $A=x+a\in S$ and $B=x+b\in Z$
meet at $x\in T$, then $y=A+b=B+a$ lies in one of $S,Z,T$.
If $y\in S$, then $b\in F(A)$, and if $y\in Z$, then $a\in F(B)$.
This proves \eqref{eq:square}. Let $D$ be the endpoints of the resulting
family of at most $6t$ pairs. Since each pair has one endpoint in $S$
and one in $Z$, we have $|D\cap S|\le 6t$ and $|D\cap Z|\le 6t$.
Every pair from $S$ and $Z$ meeting in $T$ has an endpoint in $D$.

For the second application take
\begin{equation}\label{eq:sites}
 H=Y,\qquad K=T\cup(D\cap Z),\qquad |K|\le 7t.
\end{equation}
Call a position $A\in I$ \emph{eligible} if $A$ and its two neighbors
in $S$ all lie outside $D$. Each vertex of $D\cap S$ rules out at most
itself and its two neighbors, so at most $3|D\cap S|\le 18t$
positions in $I$ are ineligible. Let $U$ be the eligible positions, with their
original transition types.

We want to translate each eligible vertex together with its two
neighbors into $Y$. Accordingly, let $F(A)$ consist of the labels
of all edges of $S$ incident to any of these three vertices.
There are at most four such edges: the two edges incident to $A$
and at most one further edge at each of its two neighbors. Thus
$|F(A)|\le 4$.

Suppose $A=x+a$ and $B=x+b$ in $U$ have different transition types
and meet at $x\in Y$, with $b\notin F(A)$ and $a\notin F(B)$.
Translate $A$ and its two neighbors by $b$, and $B$ and its two
neighbors by $a$. All six images, counted with multiplicity, belong
to $Y$ by the choice of forbidden directions. The centers have the
same image $y=A+b=B+a$. The translated neighbors give leaves at $y$
in the directions of $\tau(A)\cup\tau(B)$, at least three in all.

If $y\in T$, then $y\in K$. Otherwise $y\in Z$, so at least one leaf
belongs to $T$ since $\deg_Z(y)\le 2$. Interchanging $A$ and $B$ if
necessary, write this leaf as
\[
 L=y+\alpha=W+b,\qquad W=A+\alpha,\qquad \alpha\in\tau(A).
\]
Since $\alpha\in F(A)$ and $b\notin F(A)$, we have $\alpha\ne b$.
Thus $W=L+b\in S$ and $y=L+\alpha\in Z$ are \emph{distinct}
neighbors of $L\in T$ (Figure~\ref{fig:reflect}). By eligibility,
$W\notin D$. The first cover therefore forces $y\in D\cap Z$.
This proves \eqref{eq:square} with the sets in \eqref{eq:sites}.

\begin{figure}[htb]
\centering
\begin{tikzpicture}[font=\small]
  \coordinate (x) at (0,1.15);
  \coordinate (A) at (-3.55,.15);
  \coordinate (B) at (3.55,.15);
  \coordinate (y) at (0,-.85);
  \coordinate (W) at (-3.55,-1.28);
  \coordinate (L) at (-1,-1.95);
  \coordinate (U) at (3.55,-1.28);
  \coordinate (R) at (1,-1.95);
  \coordinate (Ag) at (-5.95,-2.1);
  \coordinate (Bg) at (5.95,-2.1);
  \coordinate (Yg) at (0,-3.05);
  \draw[cut] (A) -- node[lab,above] {$a$} (x)
                 -- node[lab,above] {$b$} (B)
                 -- node[lab,above] {$a$} (y)
                 -- node[lab,above] {$b$} (A);
  \draw[object] (W) -- node[lab,right] {$\alpha$} (A)
                    -- node[lab,above left] {$\gamma$} (Ag);
  \draw[object] (U) -- node[lab,left] {$\beta$} (B)
                    -- node[lab,above right] {$\gamma$} (Bg);
  \draw[cut] (W) -- node[lab,above] {$b$} (L);
  \draw[cut] (U) -- node[lab,above] {$a$} (R);
  \draw[cut] (Ag) -- node[lab,above] {$b$} (Yg)
                  -- node[lab,above] {$a$} (Bg);
  \draw[outside] (L) -- node[lab,left] {$\alpha$} (y)
                     -- node[lab,right] {$\beta$} (R);
  \draw[outside] (y) -- node[lab,right,pos=.75] {$\gamma$} (Yg);
  \node[inY,label=above:$x$] at (x) {};
  \node[inS,label=above:$A$] at (A) {};
  \node[inS,label=above:$B$] at (B) {};
  \node[inY,label=above:$y$] at (y) {};
  \node[inS,label=below left:$W$] at (W) {};
  \node[inT,label=below:$L$] at (L) {};
  \node[inS,label=below right:{$B+\beta$}] at (U) {};
  \node[inY,label=below:{$y+\beta$}] at (R) {};
  \node[inS,label=below:{$A+\gamma$}] at (Ag) {};
  \node[inS,label=below:{$B+\gamma$}] at (Bg) {};
  \node[inY,label=below:{$y+\gamma$}] at (Yg) {};
\end{tikzpicture}
\caption{The square with opposite corners $A,B$ and the translates of
their two-edge paths when $\tau(A)=\{\alpha,\gamma\}$ and
$\tau(B)=\{\beta,\gamma\}$. Translation by $b$ on the left and by
$a$ on the right gives a common center $y\in Z$ and a common leaf
$y+\gamma$. The leaf $L\in T$ has neighbors $W$ and $y$ in directions
$b$ and $\alpha$, respectively.}
\label{fig:reflect}
\end{figure}
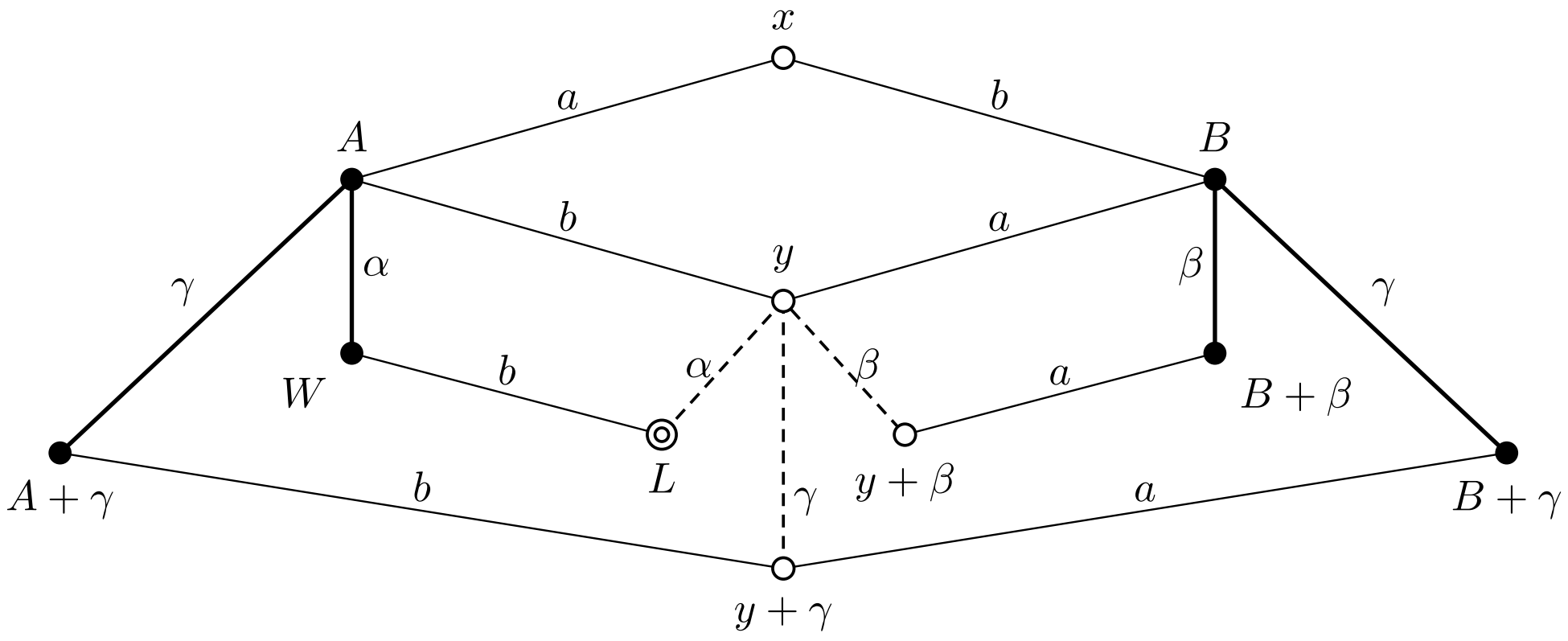

Now apply Lemma~\ref{lem:cover} with $d=4$. Its family has at most
$20|K|$ pairs. Omitting their endpoints from $U$ leaves a set $X$
with at most $2d$ exceptional neighbors at each $x\in Y$, in the
sense of Lemma~\ref{lem:count}. Hence that lemma applies with
\[
 P=8,\qquad h=|I\setminus X|\le 18t+40|K|\le 298t.
\]
Consequently
\[
 M\le 8(298+5\cdot 8+4)t=2736t\le CG.
\]
By \eqref{eq:windows}, $z\le CG$ for coils with at least twelve vertices
and $z\le CG+9$ for snakes with at least ten vertices. Including the
short cases from Section~\ref{sec:starts}, we have $z\le CG+10$ in all
cases. Substituting for $G$ gives
\[
 \bigl[2C(1-1/n)+1\bigr]z\le 2CN+10.
\]
The coefficient of $z$ is positive for $n\ge 2$. Dividing by this
coefficient and by $N$, and maximizing over the two kinds of induced
subgraphs, gives \eqref{eq:finite}. As $n\to\infty$, the right-hand
side tends to $2C/(2C+1)=5472/5473$, proving \eqref{eq:limit}.
\end{proof}

\appendix
\section{Proof of Lemma~\ref{lem:return}}\label{app:return}

Write the window with its two adjoining vertices as $v_0,\ldots,v_9$,
so that $v_1,\ldots,v_8$ form the window. Put $w_i=v_i+v_{i+1}$
for $0\le i\le 8$. We use the labels of edges within the window
as translating directions. For $1\le j\le 8$ and $1\le r\le 7$,
consider the translates $v_j+w_r$ satisfying
\begin{equation}\label{eq:translate}
 w_r\notin\{w_{j-1},w_j\},\qquad
 \min\{|j-r|,|j-r-1|\}\le 3.
\end{equation}
The first condition puts $v_j+w_r$ in $Y$, since $v_j\in I$ has
exactly the two neighbors $v_{j-1}$ and $v_{j+1}$ in $S$. The second
bounds the distance along the window from $v_j$ to the nearer endpoint
of edge $r$.

If one such translate belongs to $T$, walk from $v_j$ toward this
nearer endpoint, translating each vertex by $w_r$. The endpoint
translates to the other endpoint of edge $r$, which is in $S$.
Stopping at the first translated vertex in $S$ gives a return arm of
one to three edges. It therefore suffices to find a three-leaf star
among the translates in \eqref{eq:translate}, since every such star
meets $T$.

The three labels in any consecutive triple are distinct. An immediate
repetition would retrace an edge, and a triple $a,b,a$ would give a
chord with label $b$. For $0\le i\le 5$, let $D_i=1$ if $w_i=w_{i+3}$
and $D_i=0$ otherwise.
Two adjacent ones would give five consecutive labels $a,b,c,a,b$
whose sum is $c$, again a chord.

Suppose the translates contain no three-leaf star. We first rule out
adjacent zeros. If $D_{i-1}=D_i=0$ for $1\le i\le 4$, write
\[
 (w_{i-1},w_i,w_{i+1},w_{i+2},w_{i+3},w_{i+4})=(p,a,b,c,f,q).
\]
Then $p\ne c$ and $f\ne a$. If $q\ne a$, the following vertices form a star.
\[
\begin{array}{c|ccc}
 \text{Center}&\text{Leaf in direction }c&\text{Leaf in direction }b&
                    \text{Leaf in direction }f\\ \hline
 v_{i+3}+a & v_{i+2}+a & v_i+c & v_{i+4}+a
\end{array}
\]
Indeed, $v_{i+3}+a=v_i+b+c$, and $c,b,f$ are distinct.
Use edge $i$ for $a$ and edge $i+2$ for $c$. The inequalities above
and the distinctness of consecutive triples give the exclusions in
\eqref{eq:translate}. The distances to the nearer endpoints, starting
with the center, are $2,1,2,3$, respectively.

It follows that $w_{i+4}=a=w_i$. Since $a\ne b$, we have $D_{i+1}=0$.
Thus two adjacent zeros extend to the right whenever there is another
bit. Reversing the path sends $(j,r)$ to $(9-j,8-r)$, preserves
\eqref{eq:translate}, and reverses the six bits. Hence adjacent zeros
also extend to the left. Any two adjacent zeros would force all six
bits to be zero. Then $w_{i+4}=w_i$ for $1\le i\le 4$, giving
$v_9=v_1$, a contradiction.

\begin{samepage}
The bits must therefore alternate. Reversing if necessary, we may
assume $D_0=1$. Then
$(w_0,\ldots,w_7)=(a,b,c,a,f,c,e,f)$.
The following vertices form a star.
\[
\begin{array}{c|ccc}
 \text{Center}&\text{Leaf in direction }b&\text{Leaf in direction }c&
                    \text{Leaf in direction }e\\ \hline
 v_2+f & v_1+f & v_3+f & v_7+a
\end{array}
\]
Indeed, $v_7+a=v_2+f+e$. Consecutive triples and $D_1=0$ give
$f\notin\{a,b,c\}$. Also $e\ne c$, and $D_3=0$ gives $e\ne a$.
If $e=b$, the first eight labels sum to zero and $v_8=v_0$.
Thus $b,c,e$ are distinct. Using edge $4$ for $f$ and edge $3$ for
$a$ gives distances $2,3,1,3$, respectively. All the exclusions in
\eqref{eq:translate} hold, in particular $a\notin\{e,f\}$ at $v_7$.
This contradiction proves the lemma.\qed
\end{samepage}

\section*{Use of artificial intelligence}
We used AI tools to explore mathematical ideas, develop and check
arguments, run computational checks on local configurations, and
prepare the manuscript.
The authors take full responsibility for the mathematical content of the paper.

\end{document}